\documentclass[leqno,11pt,letterpaper]{amsart}

\usepackage{tikz}
\usetikzlibrary{arrows.meta,shapes.geometric}
\usepackage[full]{textcomp}
\IfFileExists{newpxmath.sty}{%
\usepackage{newpxtext}
\usepackage{times}
\usepackage{cabin} 
\usepackage{amsmath,amssymb} 
\usepackage[varqu,varl]{inconsolata} 
\usepackage[bigdelims,vvarbb]{newpxmath} 
\usepackage[cal=cm,bb=esstix,bbscaled=1.05]{mathalfa} 
}{%
\usepackage{pxfonts}
\usepackage{times}
\usepackage{helvet,courier}
\usepackage{amsmath,amssymb}
}
\usepackage[bottom=.82in,top=.85in,left=1.15in,right=1.15in]{geometry}

\usepackage{savesym}
\let\savedegree\bigtimes
\let\bigtimes\relax
\IfFileExists{mathabx.sty}{\usepackage{mathabx}}{}
\let\bigtimes\savedegree
\usepackage{hyperref}
\hypersetup{
 colorlinks,
 linkcolor={blue!90!black},
 citecolor={red!80!black},
 urlcolor={blue!50!black}
}
\usepackage{tikz}
\usetikzlibrary{decorations.markings}
\usepackage{mathrsfs}
\usepackage[all,cmtip]{xy}
\usepackage{mleftright}
\usepackage{booktabs}

\usepackage{cite}
\usepackage{enumitem}

\usepackage{graphicx}
\usepackage{caption}

\usepackage{subcaption}
\usepackage{placeins}
\usepackage{comment}

\newcommand{\beq}{\begin{equation}}
\newcommand{\eeq}{\end{equation}}
\newcommand{\beqs}{\begin{equation*}}
\newcommand{\eeqs}{\end{equation*}}

\newcommand{\beqa}{\begin{eqnarray}}

\newcommand{\eeqa}{\end{eqnarray}}

\newcommand{\Real}{\operatorname{Re}}

\newcommand{\bds}{\boldsymbol}

\newcommand{\tU}{\widetilde{U}}

\setlist[enumerate]{labelsep=*, leftmargin=1.5pc}
\setlist[enumerate]{label=\normalfont(\roman*), ref=\roman*}

\newtheorem{theorem}{Theorem}[section]

\theoremstyle{definition}

\newtheorem{remark}[theorem]{Remark}
\newtheorem{definition}[theorem]{Definition}

\numberwithin{equation}{section}

\newcommand{\IGNORE}[1]{}
\newcommand{\ignore}[1]{}

\newcommand{\mbb}[1]{\mathbb{#1}}

\newcommand{\mc}[1]{\mathcal{#1}}

\newcommand{\lin}{{\text{lin}}}
\newcommand{\Id}{{\text{Id}}}
\usepackage{xcolor}
\usepackage{etoolbox}
\makeatletter
\pretocmd\@bibitem{\color{black}\csname keycolor#1\endcsname}{}{\fail}
\newcommand\citecolor[1]{\@namedef{keycolor#1}{\color{blue}}}
\makeatother

\usepackage{comment}

\newcommand{\req}[1]{(\ref{#1})}

\newsavebox{\thalfbox}
\sbox{\thalfbox}{$\textstyle\frac{1}{2}$}

\usepackage{mathtools,booktabs,array,placeins}

\theoremstyle{remark}
 
\newcommand{\T}{\mathbb T}
\newcommand{\R}{\mathbb R}

\newcommand{\av}[1]{\left\langle #1\right\rangle}

\allowdisplaybreaks[2]
\hypersetup{pdftitle={Quasi-periodic traveling waves of the Kawahara equation}}

\begin{document}
\title{Quasi-periodic traveling waves of the Kawahara equation}
\author{Mariia Iepishkina}
\address[Mariia Iepishkina]{Department of Computer Science,
New Jersey Institute of Technology,\newline
\hspace*{\parindent}Newark, NJ 07102, USA}
\email{\href{mailto:mi347@njit.edu}{mi347@njit.edu}}

\author{Xinyu Zhao}
\address[Xinyu Zhao]{Department of Mathematical Sciences,
New Jersey Institute of Technology,\newline
\hspace*{\parindent}Newark, NJ 07102, USA}
\email{\href{mailto:xinyu.zhao@njit.edu}{xinyu.zhao@njit.edu}}

\subjclass[2020]{Primary 35C07; Secondary 35B32, 37J40, 65N35}
\keywords{Kawahara equation, quasi-periodic traveling waves, KAM theory,
small divisors, Fourier spectral methods, secondary bifurcation}

\begin{abstract}
We study spatially quasi-periodic traveling waves of the Kawahara
equation. We investigate two types of such waves: those arising
through primary bifurcation from the trivial solution and those
arising through secondary bifurcation from periodic traveling waves
of nonzero amplitude. For prescribed wave numbers $1$ and $k>1$,
with $k$ Diophantine, we use a parameter-dependent
Kolmogorov--Arnold--Moser (KAM) theorem to prove the existence of
small-amplitude waves of the first type.
We compute both types of waves numerically.
We also develop a Fourier spectral method that exploits the
anisotropic decay of the Fourier coefficients associated with
small divisors. Aligning the long sides of the truncation rectangle
with the small-divisor lines substantially reduces the number of
unknown coefficients compared with the enclosing axis-aligned
rectangle.
 
\end{abstract}

\maketitle

\section{Introduction}\label{sec:introduction}
\begin{figure}[!htbp]
\centering
\begin{tikzpicture}[scale=0.45,x=5.3cm,y=1.75cm,>=Stealth]
  \definecolor{waveblue}{RGB}{36,100,155}
  \pgfmathsetmacro{\kres}{sqrt(2)}
  \pgfmathsetmacro{\qzero}{sqrt(3)}
  \draw[->] (0,0) -- (1.93,0) node[right] {$q$};
  \draw[->] (0,0) -- (0,2.65) node[above] {$c$};
  \node[below left] at (0,0) {$0$};
  \draw[dashed,black!70] (0,2) -- (1.82,2);
  \node[left] at (0,2) {$c_0$};
  \draw[dashed,black!70] (1,0) -- (1,2);
  \draw[dashed,black!70] (\kres,0) -- (\kres,2);
  \node[below=2pt] at (1,0) {$k_1$};
  \node[below=2pt] at (\kres,0) {$k_2$};
  \node[below=2pt] at (\qzero,0) {$\sqrt{\gamma}$};
  \draw[waveblue,line width=1.2pt,domain=0:\qzero,samples=181]
    plot (\x,{\x*\x*(3-\x*\x)}) -- (\qzero,0);
  \fill[red!85!black] (1,2) circle[radius=4pt];
  \fill[red!85!black] (\kres,2) circle[radius= 4pt];
\end{tikzpicture}
\caption{Linear dispersion relation $c(q)=\gamma q^2-q^4$ for $\gamma>0$. The modes with
wave numbers $k_1$ and $k_2$ travel at the same speed $c_0$.}
\label{fig:dispersion}
\end{figure}
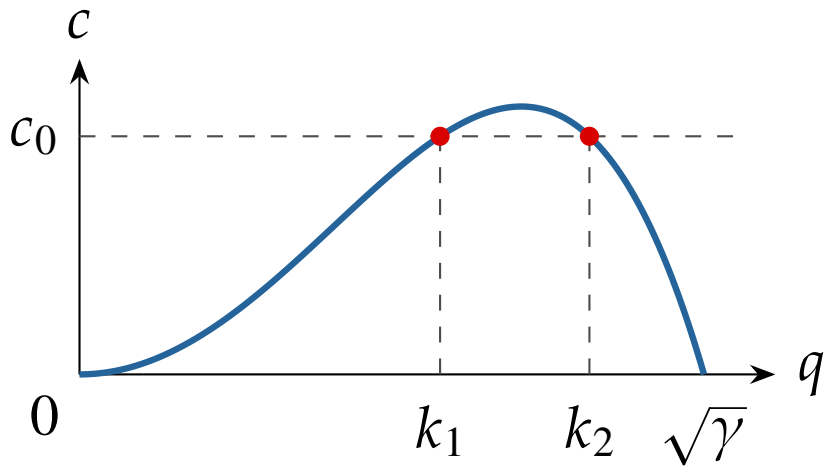

The Kawahara equation \cite{Kawahara:72:oscillatory}
\beq \label{eq:Kawahara}
u_t + uu_x + \gamma u_{xxx} + u_{xxxxx} = 0,
\eeq
serves as a weakly nonlinear model for long gravity-capillary
waves when the Bond number is close to $1/3$
\cite{Schneider:Wayne:02:capillary}. Here $u$ denotes the wave
elevation and $\gamma$ controls the strength of third-order
dispersion. For traveling waves of the form $u(x,t)=U(x+ct)$,
the linear dispersion relation is given by
$c(q)=\gamma q^2-q^4$, where $q$ is the wave number.
When $\gamma>0$, the competition between third- and fifth-order
dispersion allows linear waves of distinct wavelengths to travel
at the same speed. In particular, as shown in
\autoref{fig:dispersion}, for each $0<c_0<\gamma^2/4$,
there exist two distinct positive wave numbers $k_1<k_2$
such that $c(k_1)=c(k_2)=c_0$. Consequently, any superposition
of these two linear modes also travels at speed $c_0$.
Taking $k_1$ as the unit of wave number and rescaling $c$
and $\gamma$ accordingly, we obtain the following family
of even solutions of the linearized traveling-wave equation:
\beqs
U_0(x)=a\cos x+b\cos(kx),\qquad
c_0=k^2,\qquad \gamma_0=1+k^2,
\eeqs
where $k=k_2/k_1>1$.

When $k\geq2$ is an integer, resonance between the fundamental mode and its $k$th harmonic gives rise to periodic traveling waves known as Wilton ripples \cite{Wilton:15}.
For weakly nonlinear models of water waves, Akers and Nicholls \cite{Akers:Nicholls:21:Wilton,Akers:Nicholls:21:analytic} studied the existence and analyticity of Wilton ripples, while Langer, Trichtchenko, and Akers \cite{Langer:Trichtchenko:Akers:24} derived formal asymptotic expansions for higher-order resonances.
Akers \cite{Akers:25:ripples} investigated how these branches are embedded in two-dimensional solution sheets as the dispersion parameter varies.
For the Kawahara equation, Creedon \cite{Creedon:26:Wilton} proved the existence of small-amplitude Wilton ripples for every integer $k\geq2$.
Sprenger, Bridges, and Shearer \cite{Sprenger:Bridges:Shearer:23} studied a different class of traveling waves that approach distinct periodic wave trains as $x\to\pm\infty$.

When $k$ is irrational and $ab\ne0$, the linear profile $U_0$ is spatially quasi-periodic.
 This observation raises two questions. Does the nonlinear equation admit small-amplitude quasi-periodic traveling waves with leading profile $U_0$ and the same prescribed wave numbers? Can a secondary branch of quasi-periodic traveling waves bifurcate from a branch of periodic waves at nonzero amplitude?
We address the first question both analytically and numerically and the second by numerical continuation.

Both questions appear in the study of the full water-wave equations.
Bridges and Dias \cite{Bridges:Dias:96} used a spatial Hamiltonian formulation to construct weakly nonlinear approximations of quasi-periodic gravity-capillary waves.
Wilkening and Zhao \cite{quasi:trav,quasi:finite} computed families of quasi-periodic traveling waves in infinite and finite depth.
They also located quasi-periodic bifurcations from periodic traveling waves and continued the resulting secondary branches \cite{quasi:bifur,quasi:finite}.
In a related study, Dyachenko and Semenova \cite{Dyachenko:Semenova:23} studied quasi-periodic perturbations of Stokes waves using the linearized Babenko equation.

 For irrational $k$, the wave numbers $q=j_1+kj_2$, $(j_1,j_2)\in\mbb Z^2$, generated by nonlinear interactions form a dense subset of $\mbb R$.
At $(c_0,\gamma_0)=(k^2,1+k^2)$, the Fourier symbol of the linearized traveling-wave operator is $(q^2-1)(q^2-k^2)$. 
Even after removing the four resonant modes $q=\pm1,\pm k$, this symbol takes values arbitrarily close to zero.
The inverse on the complement of the kernel is therefore unbounded on a fixed Sobolev space.
This small-divisor problem \cite{moser:73,Berti:11:Hamiltonian} prevents a direct application of the Lyapunov--Schmidt reduction used by Creedon \cite{Creedon:26:Wilton} in the periodic setting.
Similar difficulties arise in the construction of water waves that are quasi-periodic in time \cite{Baldi:Berti:Haus:Montalto:18,Berti:Montalto:20,Berti:Franzoi:Maspero:21,Berti:Franzoi:Maspero:24}.

To address the small-divisor problem, we recast the traveling-wave
equation as a Hamiltonian system with two degrees of freedom in
which the spatial variable $x$ plays the role of time. The linear
profile $U_0$ corresponds to quasi-periodic motion on an invariant
two-torus. After removing the first-order perturbation by a
canonical transformation, we apply a parameter-dependent
Kolmogorov--Arnold--Moser (KAM) theorem
\cite{Poschel:01:KAM,Bounemoura:24:KAM} to establish the
persistence of this torus with the prescribed wave numbers
$1$ and $k$ by suitably adjusting $c$ and $\gamma$. 
The Diophantine condition on $k$ controls the small divisors
in the KAM iteration.

 More precisely, let $k>1$ be a fixed Diophantine number and set $\epsilon=a+b$. In \autoref{thm:existence}, we prove that for all sufficiently small $a,b>0$ with $a/b$ bounded away from zero and infinity, there exist real parameters $c$ and $\gamma$ and a real-valued, even, analytic parent function $\tU$ on $\mbb T^2$ such that $u(x,t)=U(x+ct)$ solves \eqref{eq:Kawahara}, where $U(x)=\tU(x,kx)$ and
\begin{gather*}
\tU(x_1,x_2)=a\cos x_1+b\cos x_2+O(\epsilon^2),\\
c=k^2+O(\epsilon^2),\qquad \gamma=1+k^2+O(\epsilon^2).
\end{gather*}

Another contribution of this paper is the development of an efficient Fourier spectral method for computing spatially quasi-periodic traveling waves.
The small divisors that complicate the existence proof also pose numerical challenges.
As in earlier computations of quasi-periodic traveling water waves \cite{quasi:trav,quasi:finite}, we observe that the Fourier coefficients of the parent function decay much more slowly along directions parallel to the small-divisor lines $j_1+kj_2=\pm1,\pm k$ than in the transverse direction.
To resolve the slowly decaying modes, a conventional axis-aligned truncation requires large cutoffs in both coordinate directions. It therefore retains many modes with negligible Fourier coefficients.

To overcome this difficulty, we introduce an anisotropic Fourier
truncation aligned with the small-divisor lines.
Motivated by the plane-wave approximation of Wang et al.~\cite{Massatt:25:planewave} for quantum incommensurate systems, we retain the Fourier modes inside a rotated rectangle whose long sides are parallel to the small-divisor lines.
This allows us to refine the resolution independently in the directions of slow and rapid decay.
 Compared with the enclosing axis-aligned rectangle, this truncation substantially reduces the number of unknown Fourier coefficients and hence the number of columns in the Jacobian of the nonlinear least-squares problem.

The paper is organized as follows.
We derive the traveling-wave equation in \autoref{sec:trav} and state the existence theorem in \autoref{sec:quasi}.
Sections~\ref{sec:hamiltonian} and~\ref{sec:proof} give the Hamiltonian formulation and the proof of the theorem, respectively.
We describe the numerical methods in \autoref{sec:method} and present the numerical results in \autoref{sec:results}.
We conclude in \autoref{sec:conclusion} with a discussion of future directions.

\section{Governing equation for traveling waves}\label{sec:trav}
 
 Traveling-wave solutions of the Kawahara equation take the form
\[
u(x,t)=U(x + ct),  
\]
where $c>0$ is the speed of a wave traveling to the left.
Substituting this expression into \eqref{eq:Kawahara} gives
\[
cU' + UU' + \gamma U''' + U'''''=0,
\]
where primes denote differentiation with respect to $x$.
Integrating once yields
\beq \label{eq:Kawahara:trav}
cU+\frac12U^2+\gamma U''+U''''= B,
\eeq
where $B$ is a constant of integration. 

In this paper, we set $B=0$ and allow the mean of $U$ to vary.
 Suppose that a non-constant periodic or quasi-periodic profile $U$ satisfies \eqref{eq:Kawahara:trav} with $B=B_0$.
For any constant $s$, the shifted profile $U_s=U+s$ satisfies the same equation with
\[
c_s=c-s,\qquad B_s=B_0+cs-\frac12s^2.
\]
Taking the spatial mean of \eqref{eq:Kawahara:trav} gives $c^2+2B_0=\av{(c+U)^2}>0$, where $\av{\cdot}$ denotes the spatial mean. Thus $s=c-\sqrt{c^2+2B_0}$ gives $B_s=0$ and $c_s=\sqrt{c^2+2B_0}>0$.
Equation~\eqref{eq:Kawahara:trav} is also invariant under reflection: if $U(x)$ is a solution, so is $U(-x)$.
For simplicity, we restrict our attention to real-valued even solutions, whose Fourier coefficients are real.

 Linearizing \eqref{eq:Kawahara:trav} at $U=0$ with $B=0$ gives the dispersion relation
\beq \label{eq:dispersion}
c=\gamma q^2-q^4,
\eeq
where $q$ is the wave number.
 For $\gamma>0$ and $0<c<\gamma^2/4$, the two positive roots of \eqref{eq:dispersion} are given by
\beqs
 k_1^2=\frac{\gamma-\sqrt{\gamma^2-4c}}2,\qquad
k_2^2=\frac{\gamma+\sqrt{\gamma^2-4c}}2.
\eeqs
In the even subspace, the kernel is two-dimensional, spanned by $\cos(k_1x)$ and $\cos(k_2x)$. To normalize the wave numbers, set $y=k_1x$ and $V(y)=k_1^{-4}U(y/k_1)$. Then $V$ satisfies \eqref{eq:Kawahara:trav} with $B=0$ and parameters $c/k_1^4$ and $\gamma/k_1^2$. In the rescaled variables, we write 
\beqs
k_1=1,\qquad k_2=k>1.
\eeqs
Therefore, the corresponding resonance condition becomes
\beqs
\gamma_0 = 1 + k^2, \qquad c_0 = k^2. 
\eeqs
The general even solution of the linearized problem is
\beqs
U_0 = a \cos(x) + b \cos(k x), \qquad a, b \in \mbb R. 
\eeqs
When both amplitudes are nonzero, $U_0$ is periodic if and only
if $k$ is rational. In particular, integer ratios $k\geq2$
correspond to the Wilton ripple problem. If $k$ is irrational,
$U_0$ is spatially quasi-periodic, suggesting the existence of
quasi-periodic traveling waves for the nonlinear problem.

\section{Quasi-periodic traveling solutions}\label{sec:quasi}
We consider quasi-periodic profiles with two quasi-periods, represented by 
\beq
U(x) = \tU(x,kx), \qquad
\tU(x_1,x_2)
= \sum_{j_1,j_2\in\mbb Z}
\widehat U_{j_1,j_2} e^{i(j_1x_1+j_2x_2)},
\eeq
where $k$ is irrational and $\tU$ is a real-valued, real-analytic
function on $\mbb T^2 := (\mbb R/(2\pi\mbb Z))^2$, called the
parent function of $U$.
We choose $s>0$ sufficiently small that $\tU$ admits a bounded
holomorphic extension to the complex strip
\begin{equation*}
\mbb T_s^2
:=
\left\{
\bds x\in\mbb C^2/(2\pi\mbb Z)^2 :
|\operatorname{Im}\bds x|_\infty<s
\right\}.
\end{equation*}
Using the same notation for this extension, we define the
analytic supremum norm by
\begin{equation*}
\|\tU\|_s
:= \sup_{\bds x\in\mbb T_s^2} |\tU(\bds x)|.
\end{equation*}
As in \autoref{sec:trav}, we restrict attention to real-valued even profiles. Since the orbit $(x,kx)$ is dense in $\mbb T^2$, evenness of $U$ is equivalent to the simultaneous reflection symmetry
\beqs
\widetilde U(x_1, x_2) = \widetilde U(-x_1, -x_2).
\eeqs
Consequently, $\widehat U_{-j_1,-j_2}=\widehat U_{j_1,j_2}\in\mbb R$.

 For irrational $k$, nonzero coefficients at both $(1,0)$ and $(0,1)$ suffice to ensure that $U$ is genuinely quasi-periodic.
From \req{eq:Kawahara:trav}, we derive the governing equation for $\widetilde U$ on $\mbb T^2$:
\beq \label{eq:trav:quasi}
c \widetilde U + \frac{1}{2} \widetilde U^2 + \gamma D^2 \widetilde U + D^4 \widetilde U = 0,
\eeq
where $D:=\partial_{x_1}+k\partial_{x_2}$.
At the resonant parameter values, the linearization at $\tU=0$ admits the following family of real even solutions:
\beq\label{eq:linear:sol}
\gamma_0 = 1 + k^2, \qquad c_0 = k^2, \qquad
\tU_0 = a \cos(x_1) + b \cos(x_2).
\eeq
At these parameter values, the linearized operator $L=c_0+\gamma_0D^2+D^4$ has Fourier symbol
\beqs
\widehat{L}_{j_1, j_2} = ((j_1 + k j_2)^2 -1)((j_1+kj_2)^2 - k^2).
\eeqs
Since $k$ is irrational, this symbol vanishes precisely at the four indices $\pm(1,0)$ and $\pm(0,1)$. The corresponding exponentials span the complex kernel; in the real even subspace, the kernel is spanned by $\cos (x_1)$ and $\cos (x_2)$.
There are sequences of  nonresonant lattice points with $|j_1|+|j_2|\to\infty$  whose distances to the union of the lines $j_1+kj_2=\pm1,\pm k$ tend to zero.
We refer to these lines as the \emph{small-divisor lines}.
Along these sequences, $\widehat L_{j_1,j_2}$ tends to zero.
Consequently, the inverse of $L$ on the complement of its kernel is unbounded in any fixed Sobolev norm.
This small-divisor problem precludes a direct application of the standard Lyapunov--Schmidt reduction.
The KAM argument requires a quantitative lower bound on  $|j_1+k j_2|$ for $(j_1, j_2)\in\mbb Z^2\backslash \{(0,0)\}$. We therefore impose the following Diophantine condition \cite{moser:73}.
\begin{definition} \label{def:Diophantine}
We say that $k\in\mbb R$ is Diophantine if there exist constants $\mu>0$ and $\tau>0$ such that
\beqs
|j_1+k j_2| \geq \frac{\mu}{(|j_1|+|j_2|)^\tau}
\eeqs
for all $(j_1,j_2)\in \mbb Z^2\backslash\{(0,0)\}$.
\end{definition}
For each fixed $\tau>1$, the set of $k$ satisfying this condition for some $\mu>0$ has full Lebesgue measure \cite{Poschel:01:KAM}. Since increasing $\tau$ weakens the bound, we may always take $\tau>1$ in the proof.

We use a KAM argument to prove the following existence result.
\begin{theorem}\label{thm:existence}
Fix a Diophantine $k>1$ and $0<\lambda<1$.
There exist constants $0<\epsilon_0<1$, $s_0>0$, and $C>0$ such that for every pair $a,b>0$ satisfying
\begin{equation}\label{eq:assumption:a:b}
\epsilon:=a+b<\epsilon_0,\qquad \lambda\leq a/b\leq 1/\lambda,
\end{equation}
there exist real parameters $c,\gamma$ and a real-valued, even, analytic parent function $\tU:\mbb T^2\to\mbb R$ satisfying~\eqref{eq:trav:quasi} and the estimates
\begin{align*}
|c - k^2| + |\gamma - (1+k^2)| &\leq C \epsilon^2, \\
\left\|\tU - a \cos(x_1) - b \cos(x_2)\right\|_{s_0} &\leq C \epsilon^2.
\end{align*}

\end{theorem}

\begin{remark}
The theorem yields a family of quasi-periodic traveling solutions
whose parent functions are close to the linear profiles
$\tU_0=a\cos(x_1)+b\cos(x_2)$.
The parameters $a$ and $b$ specify the leading cosine amplitudes; they do not prescribe the exact Fourier coefficients of the nonlinear solutions.
 The ratio condition bounds both $a/\epsilon$ and $b/\epsilon$ below by $\lambda/(1+\lambda)$. The estimates give $\widehat U_{1,0}=a/2+O(\epsilon^2)$ and $\widehat U_{0,1}=b/2+O(\epsilon^2)$, so both coefficients are nonzero for sufficiently small $\epsilon$. Thus $U(x)=\tU(x,kx)$ is genuinely quasi-periodic. The constants $\epsilon_0$, $s_0$, and $C$ may depend on $k$, its Diophantine constants, and $\lambda$, but are uniform over the admissible amplitude pairs.
\end{remark}

\section{The Hamiltonian structure}
\label{sec:hamiltonian}

Recall that
\[
D=\partial_{x_1}+k\partial_{x_2}.
\]
We introduce the canonical coordinates
\begin{equation*}
q_1=\tU,\qquad q_2=D\tU,\qquad
p_1=-D^3\tU-\gamma D\tU,\qquad p_2=D^2\tU.
\end{equation*}
The change of variables from $(\tU,D\tU,D^2\tU,D^3\tU)$ to $(q_1,q_2,p_1,p_2)$ is invertible.
 We define the Hamiltonian by
\begin{equation*}
H(q_1,q_2,p_1,p_2)
=p_1q_2+\frac12p_2^2+\frac{\gamma}{2}q_2^2
-\frac{c}{2}q_1^2-\frac16q_1^3.
\end{equation*}
Hamilton's equations,
\begin{equation*}
Dq_j=\partial_{p_j}H,\qquad
Dp_j=-\partial_{q_j}H,\qquad j=1,2,
\end{equation*}
take the form
\begin{equation*}
Dq_1=q_2,\qquad Dq_2=p_2,\qquad
Dp_1=cq_1+\frac12q_1^2,\qquad
Dp_2=-p_1-\gamma q_2,
\end{equation*}
where the third equation reduces to \eqref{eq:trav:quasi} upon substitution of the expressions for $p_1$ and $q_1$.

Set $\bds z=(q_1,q_2,p_1,p_2)^T$. The Hamiltonian can
be decomposed as
\begin{equation*}
H(\bds z)=H_{\lin}(\bds z)-\frac16q_1^3,
\end{equation*}
where
\begin{equation*}
H_{\lin}(\bds z)=\frac12\bds z^TS_{\lin}\bds z,
\qquad
S_{\lin}=
\begin{pmatrix}
-c&0&0&0\\
0&\gamma&1&0\\
0&1&0&0\\
0&0&0&1
\end{pmatrix}.
\end{equation*}

We next diagonalize $H_{\lin}$ by a linear canonical transformation, using the normalization $k>1$ from \autoref{sec:trav}.

We introduce parameters $\bds\nu=(\nu_1,\nu_2)$ close to $(1,k)$,
with $0<\nu_1<\nu_2$, and set
\begin{equation*}
c=\nu_1^2\nu_2^2,\qquad
\gamma=\nu_1^2+\nu_2^2,\qquad
d=\nu_2^2-\nu_1^2>0.
\end{equation*}
The Jacobian determinant of the map $(\nu_1,\nu_2)\mapsto(c,\gamma)$ is $4\nu_1\nu_2d>0$, so we may use $\bds\nu$ as a local parameter. Consider the linear change of coordinates
\begin{equation*}
\bds z=\Phi(\bds\nu)\bds Z,\qquad
\bds Z=(X_1,X_2,Y_1,Y_2)^T,
\end{equation*}
where
\begin{equation*}
\Phi(\bds\nu)=
\begin{pmatrix}
\frac1{\sqrt{d\nu_1}}
&\frac1{\sqrt{d\nu_2}}
&0&0\\[5pt]
0&0
&-\sqrt{\frac{\nu_1}{d}}
&\sqrt{\frac{\nu_2}{d}}\\[5pt]
0&0
&\nu_2^2\sqrt{\frac{\nu_1}{d}}
&-\nu_1^2\sqrt{\frac{\nu_2}{d}}\\[5pt]
-\frac{\nu_1^2}{\sqrt{d\nu_1}}
&-\frac{\nu_2^2}{\sqrt{d\nu_2}}
&0&0
\end{pmatrix}.
\end{equation*}
A direct calculation yields
\begin{equation*}
\Phi^T\mathbb J\Phi=\mathbb J,
\qquad
\mathbb J=
\begin{pmatrix}
0&\Id_2\\
-\Id_2&0
\end{pmatrix}.
\end{equation*}
Thus the transformation is invertible and canonical. Moreover,
\begin{equation*}
\Phi^TS_{\lin}\Phi
=\operatorname{diag}(-\nu_1,\nu_2,-\nu_1,\nu_2),
\end{equation*}
so it diagonalizes $H_{\lin}$.

Continuing to denote the transformed Hamiltonian by $H$, we obtain
\begin{equation*}
H(\bds Z;\bds\nu)
=-\frac{\nu_1}{2}(X_1^2+Y_1^2)
+\frac{\nu_2}{2}(X_2^2+Y_2^2)
-\frac16\left(
\frac{X_1}{\sqrt{d\nu_1}}
+\frac{X_2}{\sqrt{d\nu_2}}
\right)^3.
\end{equation*}
The quadratic part describes two uncoupled harmonic oscillators with opposite energy signs.
The first row of $\Phi$ gives the following reconstruction formula for the parent function:
\begin{equation*}
\tU = q_1=\frac{X_1}{\sqrt{d\nu_1}}
+\frac{X_2}{\sqrt{d\nu_2}}.
\end{equation*}

For an amplitude pair satisfying \eqref{eq:assumption:a:b}, set
\begin{equation*}
\epsilon=a+b,\qquad
a_*=\frac{a}{\epsilon},\qquad
b_*=\frac{b}{\epsilon}.
\end{equation*}
The normalized amplitudes satisfy
\begin{equation*}
a_*+b_*=1,\qquad
\frac{\lambda}{1+\lambda}
\le a_*,b_*\le
\frac{1}{1+\lambda}.
\end{equation*}
Rescale the variables and Hamiltonian by
\begin{equation*}
\bds Z=\epsilon\widetilde{\bds Z},
\qquad
H_\epsilon(\widetilde{\bds Z};\bds\nu)
=\epsilon^{-2}H(\epsilon\widetilde{\bds Z};\bds\nu).
\end{equation*}
The factor $\epsilon^{-2}$ ensures that the rescaled variables satisfy Hamilton's equations with the same directional derivative $D$.

For notational convenience, we henceforth drop the tildes on the
scaled variables. With this convention, their relation
to the original canonical coordinates is
\begin{equation*}
\bds z=\epsilon\Phi(\bds\nu)\bds Z.
\end{equation*}
The scaled Hamiltonian is therefore
\begin{equation}\label{eq:scaled:H}
H_\epsilon(\bds Z;\bds\nu)
=-\frac{\nu_1}{2}(X_1^2+Y_1^2)
+\frac{\nu_2}{2}(X_2^2+Y_2^2)
-\frac{\epsilon}{6}\left(
\frac{X_1}{\sqrt{d\nu_1}}
+\frac{X_2}{\sqrt{d\nu_2}}
\right)^3.
\end{equation}

For $J_1,J_2>0$, we introduce action--angle coordinates:
\begin{equation*}
X_j=\sqrt{2J_j}\cos\theta_j,\qquad
Y_j=-\sqrt{2J_j}\sin\theta_j,\qquad
J_j=\frac12(X_j^2+Y_j^2),\qquad j=1,2.
\end{equation*}
Here $J_j$ is half the squared oscillator radius and $\theta_j$ is the phase.
The transformation is canonical since $dX_j\wedge dY_j=d\theta_j\wedge dJ_j$.
In action--angle coordinates, the scaled Hamiltonian becomes
\begin{equation*}
H_\epsilon(\bds\theta,\bds J;\bds\nu)
=H_{\lin}(\bds J;\bds\nu)
+\epsilon P(\bds\theta,\bds J;\bds\nu),
\end{equation*}
where
\begin{align*}
H_{\lin}(\bds J;\bds\nu)
&=-\nu_1J_1+\nu_2J_2,\\
P(\bds\theta,\bds J;\bds\nu)
&=-\frac16\left(
L_1(\bds J;\bds\nu)\cos\theta_1
+L_2(\bds J;\bds\nu)\cos\theta_2
\right)^3,\\
L_j(\bds J;\bds\nu)
&=\sqrt{\frac{2J_j}{d\nu_j}},\qquad j=1,2.
\end{align*}

To reconstruct the parent function, let $(\bds\theta(x_1,x_2),\bds J(x_1,x_2))$ parametrize an invariant torus on which Hamilton's equations hold with the directional derivative $D$. The first row of $\bds z=\epsilon\Phi(\bds\nu)\bds Z$ then gives
\begin{equation}\label{eq:solution}
\tU(x_1,x_2)
=\epsilon\sum_{j=1}^2
L_j\bigl(\bds J(x_1,x_2);\bds\nu\bigr)
\cos\theta_j(x_1,x_2).
\end{equation}

We next identify the reference torus corresponding to the linear
profile. Set
\begin{equation*}
\bds\nu^*=(1,k),\qquad
d^*=k^2-1,\qquad
J_1^*=\frac{d^*a_*^2}{2},\qquad
J_2^*=\frac{d^*k b_*^2}{2}.
\end{equation*}
At $\bds\nu=\bds\nu^*$, the unperturbed Hamiltonian is
\begin{equation*}
H_{\lin}(\bds J;\bds\nu^*)=-J_1+kJ_2.
\end{equation*}
The corresponding Hamilton equations are 
\begin{equation*}
D\theta_1=-1,\qquad
D\theta_2=k,\qquad
DJ_1=DJ_2=0.
\end{equation*}
These equations are satisfied by the reference torus
\begin{equation*}
\bds\theta^*(x_1,x_2)=(-x_1,x_2),\qquad
\bds J(x_1,x_2)=\bds J^*,
\end{equation*}
with the angles modulo $2\pi$.
The minus sign in $\theta_1^*=-x_1$ records the rotation direction
of the first oscillator, whose quadratic energy is negative.

By construction,
\begin{equation*}
L_1(\bds J^*;\bds\nu^*)=a_*,\qquad
L_2(\bds J^*;\bds\nu^*)=b_*.
\end{equation*}
Thus \eqref{eq:solution} gives the linear parent function
\begin{align*}
\tU_0(x_1,x_2)
&=\epsilon a_*\cos(-x_1)+\epsilon b_*\cos x_2\\
&=a\cos x_1+b\cos x_2.
\end{align*}
The bounds on $a_*$ and $b_*$ keep both reference actions uniformly bounded away from zero. Since $d^*>0$ and $\nu_j^*>0$, the square roots in the action--angle transformation and in $L_j$ admit holomorphic branches near $(\bds J^*,\bds\nu^*)$ that are positive on the real domain. 
The neighborhood radii can be chosen independently of the admissible amplitude pair.

\section{Proof of the existence theorem}\label{sec:proof}
We use the following fixed-frequency consequence of P\"oschel's parameter-dependent KAM theorem \cite[Theorem~A]{Poschel:01:KAM}, with the correction to its proof given by Bounemoura \cite{Bounemoura:24:KAM}.

For $s,r,h>0$, we define
\begin{equation*}
\mathcal D_{s,r}=\T_s^2\times\{\bds I\in\mathbb C^2:|\bds I|_\infty<r\}, \qquad
\mc O_h(\bds\omega)=\{\bds \beta\in\mathbb C^2:
|\bds\beta-\bds\omega|_\infty<h\}.
\end{equation*}
We write $\|F\|_{s,r,h}$ for the supremum norm on $\mathcal D_{s,r}\times\mc O_h(\bds\omega)$ and $\|f\|_s$ for the supremum norm on $\T_s^2$.
For vector-valued functions, we use the maximum norm $\|\bds f\|=\max_j\|f_j\|$. For a torus map $\Phi$ close to the identity, we write
$\Phi(\bds\theta)=\bds\theta+\bds f(\bds\theta)
\pmod{2\pi},$
where $\bds f$ is a small periodic function. We measure the angular
displacement from the identity by the norm of $\bds f$.

\begin{theorem}[Parameter-dependent KAM theorem \cite{Poschel:01:KAM}]\label{thm:KAM}
Fix $\bds \omega\in\R^2$ satisfying
\begin{equation*}
|\bds j\cdot\bds \omega|\ge \mu|\bds j|_1^{-\tau},
\qquad \bds j\in\mathbb Z^2\setminus\{0\}
\end{equation*}
for some $\mu>0$ and $\tau>1$, and fix
$0<s,r,h\le1$. Let
\begin{equation*}
\mc H(\bds\theta, \bds I;\bds \beta)=\mc E_0(\bds \beta)+\bds\beta\cdot \bds I
                       +\mc P(\bds \theta,\bds I;\bds \beta)
\end{equation*}
be a real-analytic Hamiltonian family extending holomorphically to
$\mathcal D_{s,r}\times\mc O_h(\bds\omega)$. There are constants
$m_*,C>0$, depending on the fixed analytic domains and
Diophantine constants, such that if
\begin{equation}\label{eq:poschel:smallness}
m:=\|\mc P\|_{s,r,h}\le m_*,
\end{equation}
then there exist a real parameter $\bds\beta_\infty\in\mc O_h(\bds\omega)\cap\R^2$ and a real-analytic Lagrangian torus embedding $K:\T^2\to\T^2\times\R^2$ satisfying the invariance equation
\begin{equation}\label{eq:invariance}
X_{\mc H(\cdot\;;\; \bds\beta_\infty)}(K(\bds\psi))
=D_{\bds\psi}K(\bds\psi)\bds\omega.
\end{equation}
Here $D_{\bds\psi}K$ denotes the Jacobian of the embedding.
The embedding extends holomorphically to $\T_{s/2}^2$, and
\begin{equation}\label{eq:poschel:outputs}
|\bds\beta_\infty-\bds\omega|_\infty
+\|K-(\bds\psi,0)\|_{s/2}\le Cm.
\end{equation}
\end{theorem}

\bigskip
\begin{proof}[Proof of \autoref{thm:existence}]
To derive \autoref{thm:KAM} from Theorem~A of
\cite{Bounemoura:24:KAM}, we choose the real frequency domain
$\Omega$ to be the ball of radius $h/3$ centered at
$\bds\omega$ in the maximum norm. By the triangle inequality,
the complex $h/3$-neighborhood of $\Omega$ is contained in
$\mc O_h(\bds\omega)$. Choosing $0<\alpha<\min\{\mu,h/4\}$,
we observe that $\bds\omega$ satisfies the Diophantine
condition with constant $\alpha$ and lies at a distance
$h/3>\alpha$ from the boundary of $\Omega$. Moreover, since
$s\leq1$, we have $\alpha s^{\tau+1}\leq h/3$.
With these parameters fixed, the smallness condition and
the resulting estimates in Theorem~A reduce to
\eqref{eq:poschel:smallness} and \eqref{eq:poschel:outputs},
respectively.

For the Kawahara equation with $k>1$, we set
\begin{equation*}
\bds\beta=(-\nu_1,\nu_2),\qquad
\bds\omega=(-1,k),
\end{equation*}
where $\nu_1,\nu_2>0$ are the oscillator frequencies.
Replacing $j_1$ by $-j_1$ in Definition~\ref{def:Diophantine} gives the required bound for $\bds\omega$. We increase $\tau$ to a value greater than one if necessary. In action--angle coordinates, the scaled Hamiltonian \eqref{eq:scaled:H} takes the form
\begin{equation*}
H_\epsilon(\bds\theta,\bds J;\bds\beta)
=N(\bds J;\bds\beta)+\epsilon P(\bds\theta,\bds J;\bds\beta),
\qquad
N(\bds J;\bds\beta)=\bds\beta\cdot\bds J,
\end{equation*}
where
\begin{equation*}
P=-\frac16\bigl(L_1\cos\theta_1+L_2\cos\theta_2\bigr)^3,
\qquad
L_1=\frac{\sqrt{2J_1}}{\sqrt{d\nu_1}},
\qquad
L_2=\frac{\sqrt{2J_2}}{\sqrt{d\nu_2}},
\qquad d=\nu_2^2-\nu_1^2.
\end{equation*}

 The amplitude condition \eqref{eq:assumption:a:b} keeps $\bds J^*$ in a fixed compact subset of the positive quadrant.
On sufficiently small complex neighborhoods of $\bds J^*$ and $\bds\omega$, the real parts of $J_j$ and $d\nu_j$ are bounded below by positive constants, with $\bds\nu=(-\beta_1,\beta_2)$.
The holomorphic square root on the right half-plane therefore gives uniformly bounded holomorphic functions $L_j$.
Since the cosines are bounded on a fixed complex angle strip, $P$ is holomorphic and uniformly bounded on the resulting product domain.

Since $P$ is a homogeneous cubic polynomial in $\cos\theta_1$
and $\cos\theta_2$, it has zero angle average and its Fourier
support is contained in
$\{\bds j\in\mbb Z^2:0<|\bds j|_1\leq3\}$.
To remove the $O(\epsilon)$ term in the Hamiltonian, we seek
a trigonometric polynomial $S$ with zero angle average
satisfying the homological equation
\begin{equation*}
\beta_1\partial_{\theta_1}S+\beta_2\partial_{\theta_2}S=P.
\end{equation*}
Solving mode by mode gives
\begin{equation*}
S(\bds\theta,\bds J;\bds\beta)
=
\sum_{0<|\bds j|_1\leq 3}
\frac{\widehat P_{\bds j}(\bds J;\bds\beta)}
     {i\bds j\cdot\bds\beta}
e^{i\bds j\cdot\bds\theta}.
\end{equation*}
 Only finitely many divisors occur in this step, and $\bds j\cdot\bds\omega\ne0$ for each $0<|\bds j|_1\le3$.
By continuity, we can choose $h>0$ sufficiently small and $\delta>0$
such that $|\bds\beta\cdot\bds j|\geq\delta$ for all
$\bds\beta\in\mc O_h(\bds\omega)$ and $0<|\bds j|_1\leq3$.
 Thus $S$ is holomorphic and uniformly bounded on this domain. Conjugate symmetry of the Fourier coefficients ensures that $S$ is real for real arguments.

Let $\Phi_\epsilon^t$ denote the Hamiltonian flow generated by $\epsilon S$ with $\bds\beta$ held fixed.
It satisfies
\begin{equation*}
\frac{d\bds\theta}{dt}=\epsilon S_{\bds J},\qquad
\frac{d\bds J}{dt}=-\epsilon S_{\bds\theta}.
\end{equation*}
Cauchy estimates bound $X_S$ uniformly on an intermediate
complex domain. For sufficiently small $\epsilon$, the flow from
a fixed smaller domain stays inside that intermediate domain for
$0\le t\le1$.
The flow is canonical and satisfies $\Phi_\epsilon^t=\Id+O(\epsilon)$
uniformly in $t$. It depends holomorphically on the initial
point and on $\bds\beta$.

We introduce the Poisson bracket
\begin{equation*}
\{F,G\}=F_{\bds\theta}\cdot G_{\bds J}
-F_{\bds J}\cdot G_{\bds\theta}.
\end{equation*}
Since $\{N,S\}=-P$, we have
\begin{equation*}
\frac{d}{dt}\left[(N+t\epsilon P)\circ\Phi_\epsilon^t\right]
=\left[\epsilon P+\epsilon\left\{N+t\epsilon P,S\right\}\right]
\circ\Phi_\epsilon^t
=t\epsilon^2\{P,S\}\circ\Phi_\epsilon^t.
\end{equation*}
Integrating both sides from $0$ to $1$ yields
\begin{equation*}
H_\epsilon\circ\Phi_\epsilon^1
=N+\epsilon^2R_\epsilon,\qquad
R_\epsilon=\int_0^1t\{P,S\}\circ\Phi_\epsilon^t\,dt.
\end{equation*}
The uniform derivative bounds for $P$ and $S$ on the
intermediate domain imply that $R_\epsilon$ is holomorphic
and uniformly bounded on the smaller domain.

We translate the actions by setting $\bds I=\bds J-\bds J^*$, keeping $\bds J^*$ fixed as $\bds\beta$ varies.
The resulting Hamiltonian is
\begin{equation*}
\mc H(\bds\theta,\bds I;\bds\beta)
=\left(H_\epsilon\circ\Phi_\epsilon^1\right)
(\bds\theta,\bds J^*+\bds I;\bds\beta)
=\bds\beta\cdot\bds J^*+\bds\beta\cdot\bds I
+\mc P(\bds\theta,\bds I;\bds\beta),
\end{equation*}
where
\begin{equation*}
\mc P(\bds\theta,\bds I;\bds\beta)
=\epsilon^2R_\epsilon(\bds\theta,\bds J^*+\bds I;\bds\beta).
\end{equation*}
On a fixed domain $\mc D_{s,r}\times\mc O_h(\bds\omega)$, we have
$\|\mc P\|_{s,r,h}\le C_0\epsilon^2$, uniformly in the admissible
amplitude pairs satisfying \eqref{eq:assumption:a:b}.
 For $C_0\epsilon^2\le m_*$, \autoref{thm:KAM} yields a corrected parameter $\bds\beta_\infty$ and a torus embedding $K$ satisfying \eqref{eq:invariance} and
\begin{equation}\label{eq:beta:estimate}
|\bds\beta_\infty-\bds\omega|_\infty
+\|K-(\bds\psi,0)\|_{s/2}
\le C\epsilon^2.
\end{equation}
Returning to the parameters of the Kawahara equation, we set
\begin{equation*}
\nu_{\infty,1}=-\beta_{\infty,1},\qquad
\nu_{\infty,2}=\beta_{\infty,2},\qquad
c_\epsilon=\nu_{\infty,1}^2\nu_{\infty,2}^2,\qquad
\gamma_\epsilon=\nu_{\infty,1}^2+\nu_{\infty,2}^2,
\end{equation*}
so \eqref{eq:beta:estimate} gives
\begin{equation*}
|c_\epsilon-k^2|+|\gamma_\epsilon-(1+k^2)|
\le C\epsilon^2.
\end{equation*}

To reconstruct the parent function $\tU$, write $K(\bds\psi)=(\bds\theta(\bds\psi),\bds I(\bds\psi))$ and set
\begin{equation*}
\bds\psi(\bds x)=(-x_1,x_2),\qquad
\bds W(\bds\psi)=\Phi_\epsilon^1\bigl(
\bds\theta(\bds\psi),\bds J^*+\bds I(\bds\psi);
\bds\beta_\infty\bigr).
\end{equation*}
Since $K(\bds\psi)= (\bds\psi,\bds 0)+O(\epsilon^2)$
and $\Phi_\epsilon^1=\Id+O(\epsilon)$, we have
\begin{equation}\label{eq:Theta:J:epsilon}
\bds W(\bds\psi)=(\bds\psi,\bds J^*)+O(\epsilon).
\end{equation}
 Since the action translation and $\Phi_\epsilon^1$ are canonical, the chain rule and \eqref{eq:invariance} give
\begin{equation*}
X_{H_\epsilon(\cdot\,;\,\bds\beta_\infty)}
  \bigl(\bds W(\bds\psi)\bigr)
=D_{\bds\psi}\bds W(\bds\psi)\,\bds\omega.
\end{equation*}
 Set $(\bds\Theta(\bds x),\bds J(\bds x))=\bds W(-x_1,x_2)$. Here $D\bds\psi(\bds x)=\bds\omega$, so $D[\bds W\circ\bds\psi](\bds x) =D_{\bds\psi}\bds W(-x_1,x_2)\,\bds\omega$. Thus $(\bds\Theta,\bds J)$ satisfies the scaled Hamilton equations with spatial derivative $D$. By \eqref{eq:solution}, the corresponding solution of the parent equation \eqref{eq:trav:quasi} is
\begin{equation*}
\tU(\bds x)=\epsilon\sum_{j=1}^2
L_j(\bds J(\bds x);\bds\nu_\infty)
\cos\left(\Theta_j(\bds x)\right).
\end{equation*}
 By \eqref{eq:beta:estimate}, $|\bds\nu_\infty-\bds\nu^*|_\infty=O(\epsilon^2)$, where $\bds\nu^*=(1,k)$.
 Since $L_1(\bds J^*;\bds\nu^*)=a/\epsilon$, $L_2(\bds J^*;\bds\nu^*)=b/\epsilon$, and the derivatives of $L_j$ are uniformly bounded near $(\bds J^*,\bds\nu^*)$, \eqref{eq:Theta:J:epsilon} yields
\begin{equation*}
\|\tU-a\cos(x_1)-b\cos(x_2)\|_{s_0}
\le C\epsilon^2
\end{equation*}
for a fixed $0<s_0<s/2$ independent of the admissible
amplitude pair. The reconstructed parent is holomorphic on
$\T_{s_0}^2$ and real on the real torus.

Finally, we show that $\tU$ is even.
 Define the angle reversal $\mathscr R$ by
\begin{equation*}
\mathscr R(\bds\theta,\bds I)=(-\bds\theta,\bds I).
\end{equation*}
We use the same notation for angle reversal in the
variables $(\bds\theta,\bds J)$.
 Since $P$ is even in the angles, its coefficients at $\bds j$ and $-\bds j$ agree, whereas the corresponding divisors in the Fourier formula for $S$ have opposite signs. Thus $S$ is odd in the angles. Its angular derivatives are even and its action derivatives are odd, so the flow satisfies
\begin{equation*}
\Phi_\epsilon^1\circ\mathscr R
=\mathscr R\circ\Phi_\epsilon^1.
\end{equation*}
 Since $H_\epsilon$ is even in the angles and the action translation commutes with $\mathscr R$, the transformed Hamiltonian $\mc H$ is also even in the angles. We can choose the embedding $K$ to respect this symmetry. At each KAM step \cite{Poschel:01:KAM,Bounemoura:24:KAM}, we may replace the polynomial approximation by its even part without increasing the approximation error on the symmetric domain. As above, the zero-average generator obtained by Fourier inversion is then odd in the angles, so its flow commutes with $\mathscr R$. The parameter correction is independent of the angles. Starting from $\bds\psi\mapsto(\bds\psi,0)$ and passing to the limit therefore gives
\begin{equation*}
K(-\bds\psi)
=(\bds\theta(-\bds\psi),\bds I(-\bds\psi))
=(-\bds\theta(\bds\psi),\bds I(\bds\psi)).
\end{equation*}
 Since $\Phi_\epsilon^1$ commutes with $\mathscr R$ and $\bds\psi(-\bds x)=-\bds\psi(\bds x)$, we have $\bds\Theta(-\bds x)=-\bds\Theta(\bds x)$ modulo $2\pi$ and $\bds J(-\bds x)=\bds J(\bds x)$. Consequently, the parent function $\tU$ satisfies
\begin{equation*}
\begin{aligned}
\tU(-\bds x)
&=\epsilon\sum_{j=1}^2
L_j(\bds J(-\bds x);\bds\nu_\infty)
\cos\left(\Theta_j(-\bds x)\right)\\
&=\epsilon\sum_{j=1}^2
L_j(\bds J(\bds x);\bds\nu_\infty)
\cos\left(-\Theta_j(\bds x)\right)
=\tU(\bds x),
\end{aligned}
\end{equation*}
which shows that $\tU$ is even.
\end{proof}

\section{Numerical methods}\label{sec:method}

\subsection{Fourier discretization and the objective functional}
\label{sec:object}
We represent the periodic parent function $\tU$ in two equivalent discrete forms:
\begin{itemize}
\item[(1)] Its values on a uniform $M_1\times M_2$ grid on $\mbb T^2$;
\item[(2)] The corresponding truncated Fourier series
\beqs
\tU(x_1,x_2)
\approx \sum_{j_1=-M_1/2+1}^{M_1/2}
  \;\sum_{j_2=-M_2/2+1}^{M_2/2}
\widehat U_{j_1,j_2} e^{i(j_1x_1+j_2x_2)},
\eeqs
where $M_1$ and $M_2$ are even.
\end{itemize}
We use fast Fourier transforms to convert between these representations. Coefficients outside the retained index set defined below are set to zero.

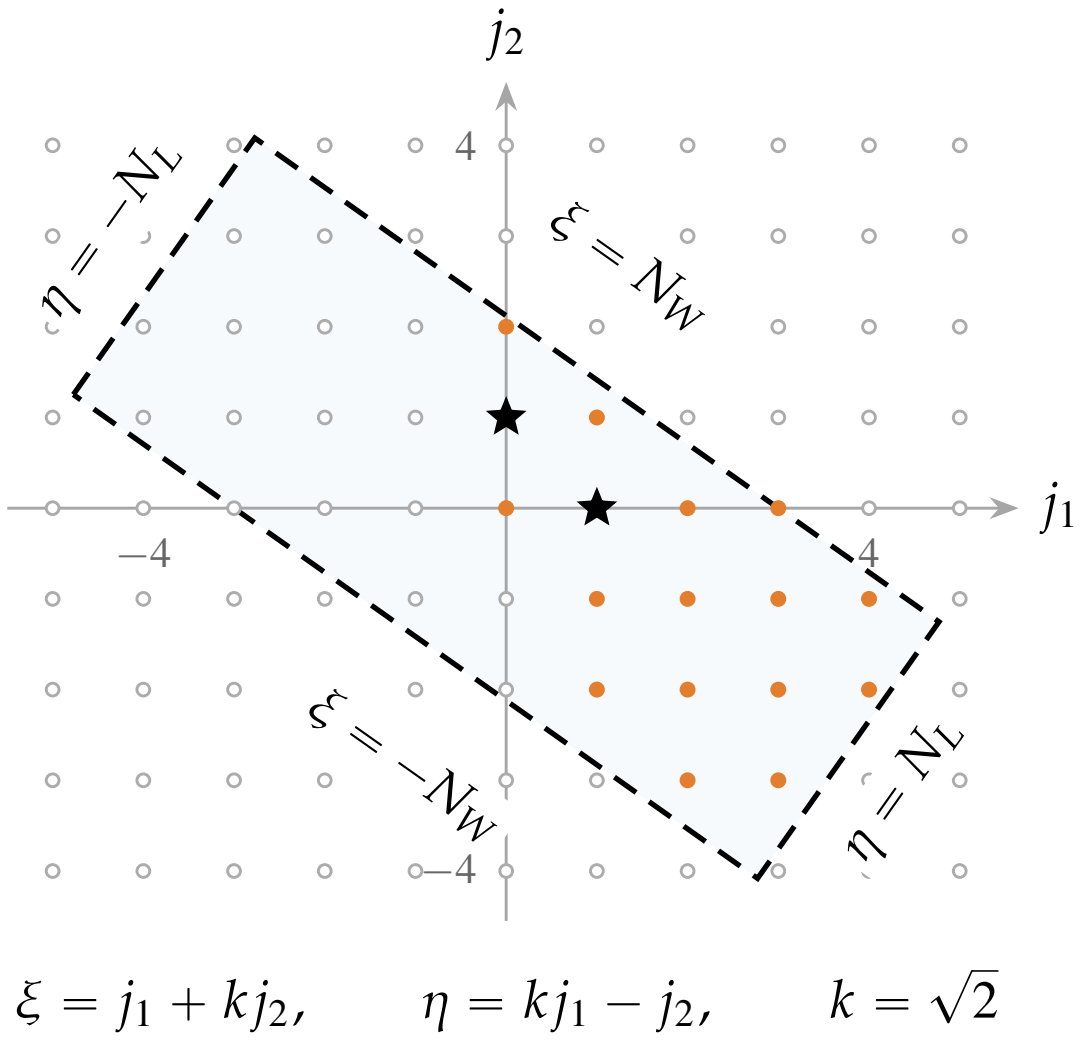
\begin{figure}[htbp]
\centering
\begin{tikzpicture}[scale=0.6,>=Stealth,font=\small]

  \def\NL{8}
  \def\NW{3}
  \pgfmathsetmacro{\k}{sqrt(2)}
  \pgfmathsetmacro{\den}{1+\k*\k}

  \definecolor{modeblue}{RGB}{104,160,211}
  \definecolor{modeorange}{RGB}{226,126,45}

  \tikzset{
    prescribed mode/.style={
      star,
      star points=5,
      star point ratio=2.25,
      draw=black,
      fill=black,
      minimum size=7pt,
      inner sep=0pt,
      outer sep=0pt
    },
    other mode/.style={
      draw=gray!65,
      fill=white,
      line width=0.55pt
    }
  }

  \coordinate (A) at
    ({(-\NW-\k*\NL)/\den},{(-\k*\NW+\NL)/\den});
  \coordinate (B) at
    ({(\NW-\k*\NL)/\den},{(\k*\NW+\NL)/\den});
  \coordinate (C) at
    ({(\NW+\k*\NL)/\den},{(\k*\NW-\NL)/\den});
  \coordinate (D) at
    ({(-\NW+\k*\NL)/\den},{(-\k*\NW-\NL)/\den});

  \fill[modeblue!5] (A)--(B)--(C)--(D)--cycle;

  \draw[->,gray!70,line width=0.55pt]
    (-5.5,0)--(5.65,0)
    node[right,text=black] {$j_1$};

  \draw[->,gray!70,line width=0.55pt]
    (0,-4.55)--(0,4.7)
    node[above,text=black] {$j_2$};

  \foreach \i in {-4,4}{
    \draw[gray!70] (\i,-0.065)--(\i,0.065);
    \node[below,font=\scriptsize,text=gray!80!black]
      at (\i,-0.1) {$\i$};
  }

  \foreach \j in {-4,4}{
    \draw[gray!70] (-0.065,\j)--(0.065,\j);
    \node[left,font=\scriptsize,text=gray!80!black]
      at (-0.1,\j) {$\j$};
  }

  \draw[black,line width=1pt,dash pattern=on 5pt off 3pt]
    (A)--(B)--(C)--(D)--cycle;

  \foreach \i in {-5,...,5}{
    \foreach \j in {-4,...,4}{

      \pgfmathtruncatemacro{\keep}{
        (abs(\i+\k*\j)<=\NW+0.00001)
        && (abs(\k*\i-\j)<=\NL+0.00001)
      }

      \ifnum\keep=1
        \pgfmathtruncatemacro{\independent}{
          (\i>0) || ((\i==0) && (\j>=0))
        }

        \ifnum\independent=1
          \pgfmathtruncatemacro{\prescribed}{
            ((\i==1) && (\j==0))
            || ((\i==0) && (\j==1))
          }

          \ifnum\prescribed=1
            \node[prescribed mode] at (\i,\j) {};
          \else
            \fill[modeorange]
              (\i,\j) circle[radius=2.5pt];
          \fi

        \else
          \draw[other mode]
            (\i,\j) circle[radius=2pt];
        \fi

      \else
        \draw[other mode]
          (\i,\j) circle[radius=2pt];
      \fi
    }
  }

  \path (B)--(C)
    node[pos=0.455,sloped,above=15pt,
         fill=white,inner sep=1.5pt]
    {$\xi=N_W$};

  \path (D)--(A)
    node[pos=0.42,sloped,below=15pt,
         fill=white,inner sep=1.5pt]
    {$\xi=-N_W$};

  \path (A)--(B)
    node[midway,sloped,above=6pt,
         fill=white,inner sep=1.5pt]
    {$\eta=-N_L$};

  \path (C)--(D)
    node[midway,sloped,below=6pt,
         fill=white,inner sep=1.5pt]
    {$\eta=N_L$};

  \node[anchor=north] at (0,-4.85)
    {$\xi=j_1+k j_2,\qquad
      \eta=k j_1-j_2,\qquad
      k=\sqrt{2}$};

\end{tikzpicture}
\caption{ Rectangular truncation of the Fourier modes.
The orange dots denote modes with unknown Fourier coefficients.
The prescribed modes $(1,0)$ and $(0,1)$ are marked with stars. }
\label{fig:rectangle}
\end{figure}

From \eqref{eq:trav:quasi}, we define the residual
\beqs
\mathcal R[c,\gamma,\tU]
= c\tU+\frac{1}{2}\tU^2+\gamma D^2\tU+D^4\tU.
\eeqs
Since $D=\partial_{x_1}+k\partial_{x_2}$, its action on a Fourier mode is given by
\beqs
D e^{i(j_1x_1+j_2x_2)}
= i(j_1+kj_2)e^{i(j_1x_1+j_2x_2)}.
\eeqs
Therefore, the physical wave number of this mode is $\xi=j_1+kj_2$.
We also introduce the orthogonal coordinate $\eta=kj_1-j_2$.
 As discussed in \autoref{sec:quasi}, the symbol of  the linearization at $(\tU,c,\gamma)=(0,c_0,\gamma_0)$ approaches zero near the lines $\xi=\pm1,\pm k$.
These lines extend in the $\eta$ direction, which motivates using different cutoffs in the $\xi$ and $\eta$ directions.
Similar anisotropic decay of the Fourier coefficients has been observed in computations of quasi-periodic traveling water waves \cite{quasi:trav, quasi:finite}.
A related anisotropic truncation was introduced by Wang et al. \cite{Massatt:25:planewave} for plane-wave approximations of quantum incommensurate systems in different directions of Fourier space. Motivated by their approach, we introduce a rotated rectangular truncation in frequency space: 
\beqs
\mathcal S_{N_L,N_W}
:=\left\{(j_1,j_2)\in\mbb Z^2:
|j_1+kj_2|\leq N_W,\quad |kj_1-j_2|\leq N_L\right\}.
\eeqs
Here $N_L$ and $N_W$ control the length and width of the
rectangle, respectively, as shown in \autoref{fig:rectangle}.
Since the Fourier coefficients decay more slowly in the
direction parallel to the small-divisor lines, we choose
$N_L>N_W$ to retain more modes in that direction.

For branches bifurcating from the trivial solution, we prescribe nonzero values of $\widehat U_{1,0}$ and $\widehat U_{0,1}$. Since $k$ is irrational, the resulting profiles are genuinely quasi-periodic. We solve for $c$, $\gamma$, and the remaining independent Fourier coefficients.
Since $\tU$ is real-valued and even, its Fourier coefficients satisfy
\beqs
\widehat U_{-j_1,-j_2}=\widehat U_{j_1,j_2}\in\mbb R.
\eeqs
Therefore, the indices of the unknown Fourier coefficients form the set
\beqs
\mathcal I_{N_L,N_W}
:=\left\{(j_1,j_2)\in\mathcal S_{N_L,N_W}:
 j_1>0\ \text{or}\ (j_1=0\ \text{and}\ j_2\geq0)\right\}
\backslash\{(1,0),(0,1)\}.
\eeqs
The mean coefficient $\widehat U_{0,0}$ is also an unknown.

The retained Fourier modes satisfy $|j_1|\leq N_1$ and $|j_2|\leq N_2$, where
\beqs
N_1=\left\lfloor\frac{N_W+|k|N_L}{1+k^2}\right\rfloor,
\qquad
N_2=\left\lfloor\frac{|k|N_W+N_L}{1+k^2}\right\rfloor.
\eeqs
Since the residual $\mathcal R$ is quadratic in $\tU$, its Fourier modes satisfy $|j_1|\leq2N_1$ and $|j_2|\leq2N_2$.
Its square therefore has Fourier modes satisfying $|j_1|\leq4N_1$ and $|j_2|\leq4N_2$.
We evaluate the residual on a uniform $M_1\times M_2$ grid, where $M_1>4N_1$ and $M_2>4N_2$.
These bounds ensure that the trapezoidal rule integrates $\mathcal R^2$ exactly. The $M_1M_2$ residual values yield an overdetermined system with $\#\mathcal I_{N_L,N_W}+2$ real unknowns, including $c$ and $\gamma$. We solve the resulting nonlinear least-squares problem by minimizing
\beqs
\begin{aligned}
\mathcal F[c,\gamma,\tU]
&=\frac{1}{8\pi^2}
\int_{\mbb T^2}\mathcal R[c,\gamma,\tU]^2
\;dx_1\,dx_2\\
&=\frac{1}{2M_1M_2}
\sum_{m_1=0}^{M_1-1}\sum_{m_2=0}^{M_2-1}
\mathcal R[c,\gamma,\tU]\!
\left(\frac{2\pi m_1}{M_1},\frac{2\pi m_2}{M_2}\right)^2.
\end{aligned}
\eeqs
 We use a variant of the Levenberg--Marquardt algorithm \cite{wilkening2012overdetermined}. To assemble the Jacobian of the residual vector, we sample the following variation on the grid and scale the samples by $1/\sqrt{M_1M_2}$:
\beqs
\delta\mathcal R
=\tU\,\delta c+D^2\tU\,\delta\gamma
+\left(c+\tU+\gamma D^2+D^4\right)\delta\tU.
\eeqs
Here $\delta\tU$ is restricted to the unknown Fourier modes indexed by $\mathcal I_{N_L,N_W}$ and their symmetric counterparts.

\subsection{Quasi-periodic bifurcations from periodic traveling solutions}

 Retaining only modes of the form $(m,0)$ gives a real, even, $2\pi$-periodic profile, denoted by $U^p$, whose Fourier  series is given by
\beqs
U^p(x) = \sum_{m\in\mbb Z} \widehat U^p_m e^{imx},
\qquad
\widehat U^p_{-m} = \widehat U^p_m \in \mbb R.
\eeqs
In our computations, we retain $N$ independent Fourier
coefficients $\widehat U^p_m$ with $0\leq m\leq N-1$.
Along the primary periodic branch, we fix $\gamma$ and use
$\widehat U^p_1$ as the continuation parameter, solving for
$c$ and the remaining $N-1$ Fourier coefficients.

To detect possible quasi-periodic bifurcations, we linearize the traveling-wave equation about $U^p$ with $c$ and $\gamma$ fixed. We denote the resulting operator on the real line by $\mathcal L$. For perturbations of the form $e^{ikx}v(x)$, where $v$ has period $2\pi$, we introduce the Bloch operator
\beqs
\mathcal L_k := e^{-ikx}\mathcal L e^{ikx}.
\eeqs
Explicitly,
\beqs
\mathcal L_k v
= \left[
\left(\frac{d}{dx}+ik\right)^4
+\gamma\left(\frac{d}{dx}+ik\right)^2
+c+U^p
\right]v.
\eeqs
In the Fourier basis $\{e^{ilx}\}_{l\in\mbb Z}$, the Bloch operator $\mathcal L_k$ has matrix entries
\beqs
\left(\operatorname{L}_k\right)_{ml}
= \left[(m+k)^4-\gamma(m+k)^2+c\right]\delta_{ml}
+\widehat U^p_{m-l},
\qquad m,l\in\mbb Z.
\eeqs
Since $U^p$ is real and even, $\operatorname{L}_k$ is real and symmetric. Let $B_k$ denote its truncation to $|m|,|l|\leq n$, with $\widehat U^p_{m-l}=0$ for $|m-l|\geq N$ in the numerical approximation. Following \cite{quasi:bifur}, we monitor the signed smallest singular value $\operatorname{sgn}(\det B_k)\,\sigma_{\min}(B_k)$. We bracket sign changes along the periodic branch and refine the zeros using Ridders' method \cite{Ridders:79:root}. Each zero identifies a candidate for a quasi-periodic bifurcation.

At a computed bifurcation point, let $(\widehat v_l)_{l=-n}^n$
be a real right singular vector of $B_k$ corresponding to its
smallest singular value. At an exact zero of the signed smallest
singular value, this vector is an eigenvector of $B_k$ associated
with the zero eigenvalue. Define
\beqs
v_0(x)=\sum_{l=-n}^{n}\widehat v_l e^{ilx}.
\eeqs
Then $e^{ikx}v_0(x)$ approximates a Bloch eigenfunction of
$\mathcal L$ associated with the zero eigenvalue.

To move from the primary periodic branch to the secondary quasi-periodic branch, we use the following real, even initial guess for the quasi-periodic solver: 
\beqs
\tU_{\mathrm{init}}(x_1,x_2)
= U^p_{\mathrm{bif}}(x_1)
+2\delta\Real\left(
e^{ix_2}v_0(x_1)
\right),
\eeqs
where $U^p_{\mathrm{bif}}$ is the periodic profile at the computed bifurcation point and $\delta$ is a small nonzero real parameter.

 Along the secondary branch, we keep $\gamma$ fixed and use $\widehat U_{0,1}$ as the continuation parameter. We solve for $c$ and the Fourier coefficients indexed by $\{(1,0)\}\cup\mathcal I_{N_L,N_W}$.

\section {Numerical results}\label{sec:results}
In all computations, we take $k=\sqrt{2}$.
For any nonzero integer pair $(j_1,j_2)$, the integer $j_1^2-2j_2^2$ is nonzero, and hence
\beqs
\left|j_1+\sqrt{2}j_2\right|
=\frac{\left|j_1^2-2j_2^2\right|}{\left|j_1-\sqrt{2}j_2\right|}
\geq \frac{1}{\sqrt{2}(|j_1|+|j_2|)}.
\eeqs
Thus $k=\sqrt{2}$ satisfies the Diophantine bound with $\mu=1/\sqrt{2}$ for every $\tau\geq1$. In particular, we may take $\tau>1$ as required in \autoref{thm:KAM}. For $k=\sqrt{2}$, the linear solution is
\beq\label{eq:initial:guess}
\gamma_0 = 3, \qquad c_0 = 2, \qquad
\tU_0(x_1, x_2) = a \cos(x_1) + b \cos(x_2).
\eeq
%

\subsection{Quasi-periodic solutions bifurcating from the trivial solution}

 Starting from the linear profile in \eqref{eq:initial:guess}, we compute three branches with fixed ratios $r=\widehat U_{1,0}/\widehat U_{0,1}$ of $1$, $5$, and $1/5$. Along each branch, we increase the two prescribed Fourier coefficients while keeping $r$ fixed. The nonlinear least-squares solver determines $c$, $\gamma$, and the remaining coefficients. We use the rectangular truncation with $N_L=256$ and $N_W=16$ and a uniform $M_1\times M_2=512\times384$ grid on $\mbb T^2$.

Throughout this section, we define the wave amplitude as
the maximum elevation above the mean,
\beqs
A := \max_{(x_1,x_2)\in\mbb T^2}
\tU(x_1,x_2)-\widehat U_{0,0}.
\eeqs
Since we set the integration constant {$B=0$}, the mean {$\widehat U_{0,0}$} is generally nonzero. 
\begin{figure}[b]
\centering
\includegraphics[width=\linewidth]{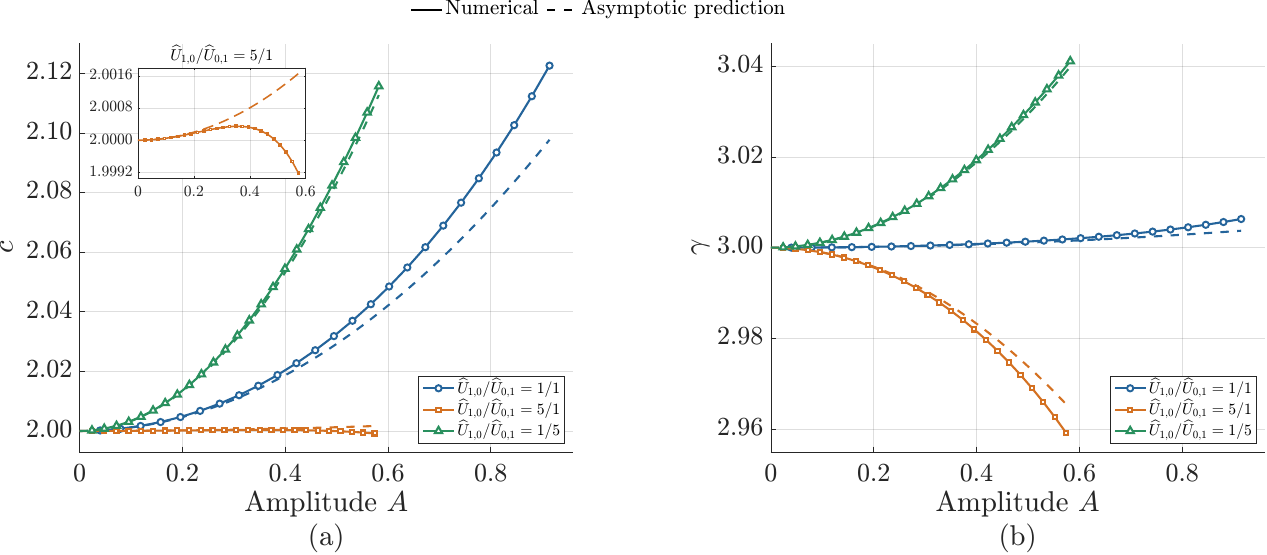}
\caption{(a)~Wave speed $c$ and (b)~dispersion parameter $\gamma$
versus the wave amplitude $A$. Solid curves with symbols
show numerical continuation; dashed curves show the quadratic asymptotic predictions. Blue, orange, and green correspond to
$r=\widehat U_{1,0}/\widehat U_{0,1}=1$, $5$, and $1/5$, respectively.
The inset enlarges the two speed curves for $r=5$.}
\label{fig:branch_curves}
\end{figure}

In \autoref{fig:branch_curves}, we plot the wave speed $c$
and the dispersion parameter $\gamma$ as functions of the
amplitude $A$ along each of the three branches.
 To distinguish the prescribed Fourier coefficients from the leading cosine amplitudes $a$ and $b$ in \autoref{thm:existence}, we write $\widehat U_{1,0}=\rho\alpha$ and $\widehat U_{0,1}=\rho\beta$, where $\alpha,\beta>0$ are fixed and $\rho\to0^+$. We use the formal expansions
\begin{align*}
\tU &= 2\rho(\alpha\cos x_1+\beta\cos x_2)
+\rho^2\tU^{(2)}+\rho^3\tU^{(3)}+\cdots,\\
c &= 2+\rho^2 c_2+\cdots,\qquad
\gamma = 3+\rho^2\gamma_2+\cdots,
\end{align*}
where the higher-order terms in $\tU$ have zero coefficients at the two prescribed modes. Imposing the solvability conditions at order $\rho^3$ gives 
\beq \label{eq:c:gamma:quadratic}
c = 2+\rho^2\left(-\frac{\alpha^2}{21}
+\frac{23\beta^2}{12}\right)+O(\rho^3), \qquad
\gamma = 3+\rho^2\left(-\frac{53\alpha^2}{84}
+\frac{59\beta^2}{84}\right)+O(\rho^3).
\eeq
Since $A=2\rho(\alpha+\beta)+O(\rho^2)$ and $r=\alpha/\beta$, we obtain
\begin{align}
c &= 2+C_r A^2+O(A^3), \qquad
C_r = \frac{161-4r^2}{336(r+1)^2},
\label{eq:c_amplitude}\\
\gamma &= 3+G_r A^2+O(A^3), \qquad
G_r = \frac{59-53r^2}{336(r+1)^2}.
\label{eq:gamma_amplitude}
\end{align}
The corresponding second-order asymptotic predictions
are shown as dashed curves in \autoref{fig:branch_curves}.
For small amplitudes, the numerical results are in excellent
agreement with the asymptotic predictions along all three
branches.

In \autoref{fig:branch_curves}(a), we observe that the wave
speed initially increases with $A$ along all three branches,
with the most pronounced increase occurring for $r=1/5$.
This is consistent with the ordering
$0<C_5<C_1<C_{1/5}$.
In particular, the relatively small value of $C_5$ accounts
for the weak dependence of the wave speed on the amplitude
along the $r=5$ branch.
However, as shown in the inset, the wave speed along this
branch attains a maximum near $A=0.35$ and subsequently
decreases, deviating from the quadratic prediction.
Capturing this nonmonotonic behavior requires higher-order
corrections in the asymptotic expansion.
Similarly, in \autoref{fig:branch_curves}(b), we observe that
the dispersion parameter $\gamma$ increases with $A$ along
the branches with $r=1$ and $r=1/5$, with a more pronounced
increase along the latter, whereas it decreases along the
branch with $r=5$.
These observations are consistent with the ordering
$G_5<0<G_1<G_{1/5}$.

\begin{figure}[!htbp]
\centering
\includegraphics[width=0.8\linewidth]{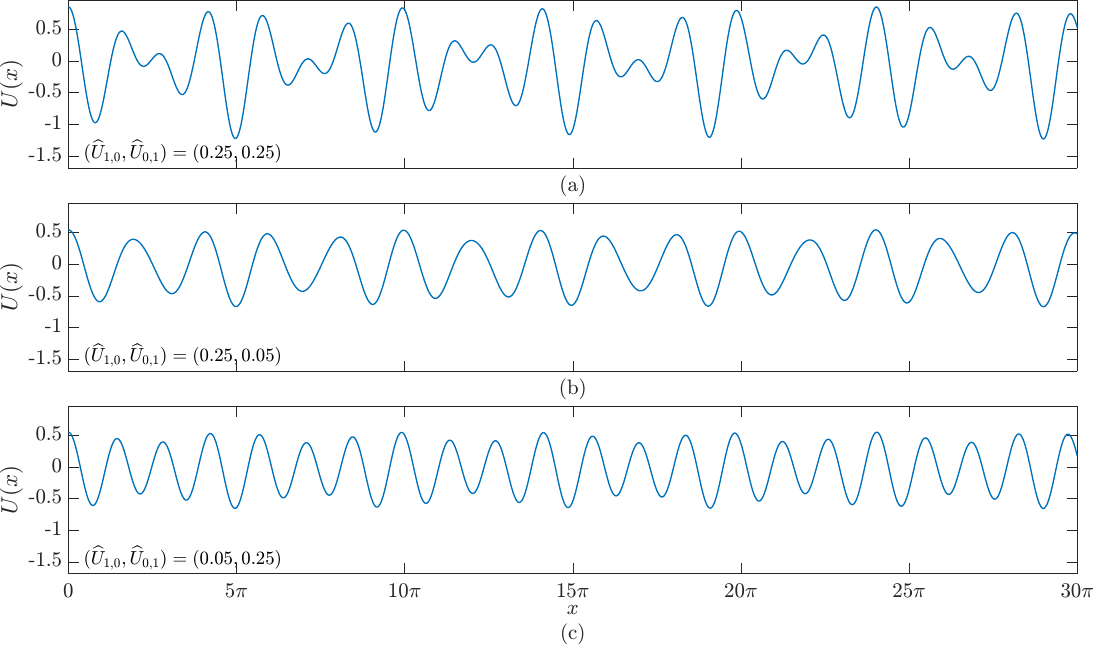}
\caption{Quasi-periodic profiles $U(x)=\tU(x,\sqrt{2}x)$ for
$0\leq x\leq30\pi$. The prescribed Fourier coefficients
$(\widehat U_{1,0},\widehat U_{0,1})$ are (a)~$(0.25,0.25)$,
(b)~$(0.25,0.05)$, and (c)~$(0.05,0.25)$.}
\label{fig:profiles}
\end{figure}

\begin{figure}[!htbp]
\centering
\includegraphics[width=0.8\linewidth]{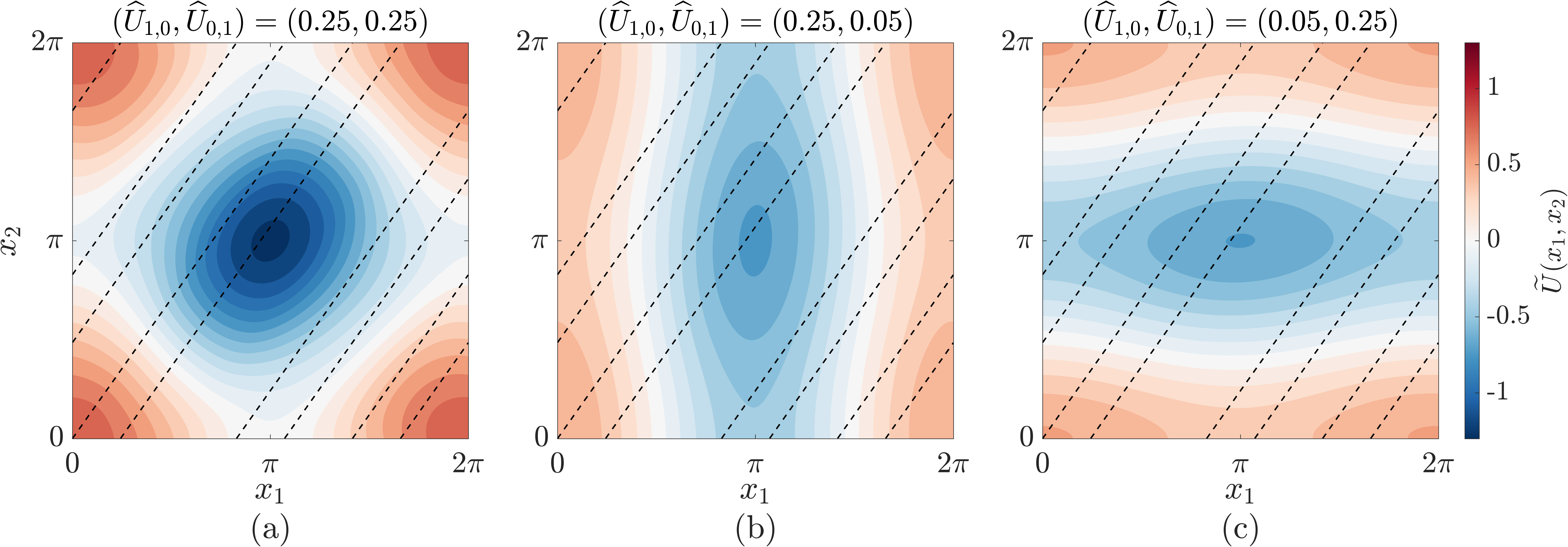}
\caption{  Contour plots of the parent functions $\tU(x_1,x_2)$ on $[0,2\pi]^2$ for the profiles in \autoref{fig:profiles}.
The black dashed lines indicate the direction of the restriction $(x_1,x_2)=(x,\sqrt{2}x)\pmod{2\pi}$.}
\label{fig:parent_contours}
\end{figure}

\begin{figure}[!htbp]
\centering
\includegraphics[width=0.85\linewidth]{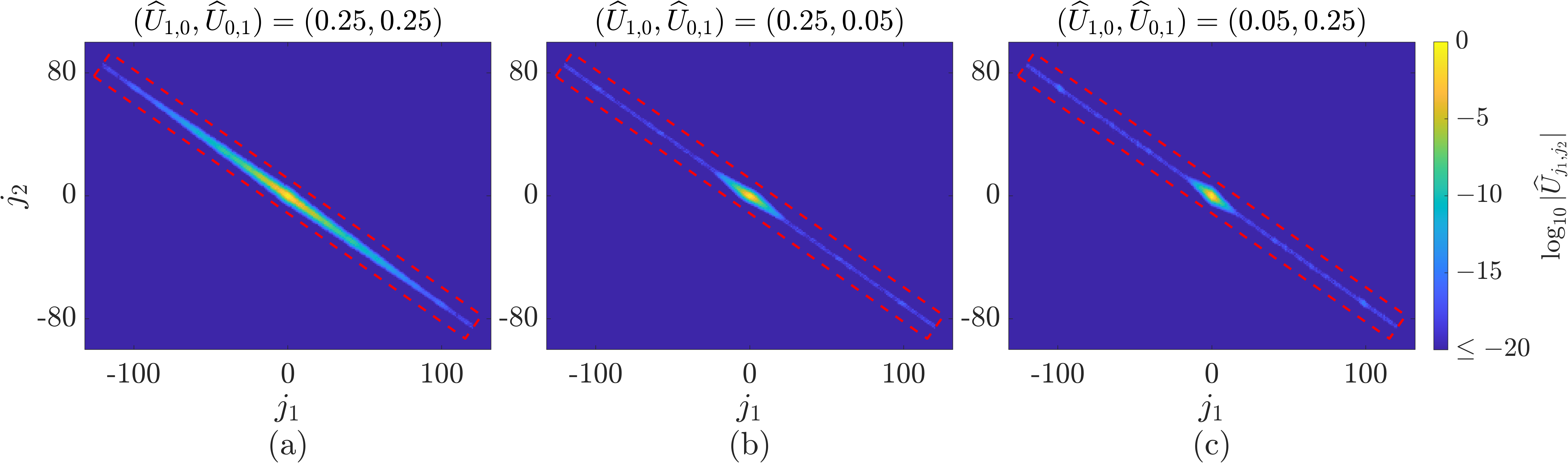}
\caption{
Fourier spectra of the parent functions in \autoref{fig:parent_contours}.
Colors show $\log_{10}|\widehat U_{j_1,j_2}|$, with the lowest color assigned to magnitudes at or below $10^{-20}$.
 The red dashed rectangles bound the retained modes $|\xi|\leq N_W$, $|\eta|\leq N_L$.}
\label{fig:fourier_spectra}
\end{figure}

 \autoref{fig:profiles} shows one representative quasi-periodic traveling wave from each branch. The corresponding contour plots in \autoref{fig:parent_contours} appear in the same order: (a)~$r=1$, (b)~$r=5$, and (c)~$r=1/5$.
The black dashed lines in \autoref{fig:parent_contours}
indicate the direction along which the parent functions
are evaluated to obtain the quasi-periodic profiles
on the real line.
When the two prescribed Fourier coefficients are equal, the parent function in \autoref{fig:parent_contours}(a) varies substantially in both the $x_1$ and $x_2$ directions.
The interaction between the two dominant modes gives rise
to substantial variations in the heights and spacing of
successive crests and troughs in the corresponding profile.
 In contrast, the parent function varies primarily in the $x_1$ direction in panel~(b) and in the $x_2$ direction in panel~(c).
The corresponding profiles resemble periodic waves with dominant wave numbers $1$ and $\sqrt{2}$, respectively, modulated by the other incommensurate wave number.

In \autoref{fig:fourier_spectra}, we plot the magnitudes
of the Fourier coefficients of the three solutions on
a logarithmic scale. The red dashed rectangles indicate
the boundaries of the truncated Fourier index sets
$\mathcal S_{N_L,N_W}$.
For all three solutions, the Fourier coefficients exhibit
strongly anisotropic decay. In particular, the coefficients
decay much more slowly along the direction parallel to
the small-divisor lines
$j_1+kj_2=\pm1,\pm k$ than in the transverse direction.
This anisotropy is especially pronounced in panel (a),
where appreciable Fourier coefficients extend considerably
further along the diagonal direction.

These observations support the use of the anisotropic
Fourier truncation introduced in \autoref{sec:object},
which allows us to resolve the slowly decaying Fourier
coefficients by choosing $N_L$ substantially larger than
$N_W$, while avoiding the computational cost associated
with retaining a large number of negligible Fourier
coefficients in the transverse direction.

\subsection{Quasi-periodic solutions bifurcating from periodic traveling waves}
We fix $k=\sqrt{2}$ and study the bifurcation of quasi-periodic
traveling waves from a branch of $2\pi$-periodic waves.
To motivate our choice of $\gamma$, we formally set $\widehat U_{0,1}=0$ in the quadratic terms of \eqref{eq:c:gamma:quadratic} and identify $\widehat U_{1,0}$ with the first periodic Fourier coefficient $\widehat U^p_1$. This yields the formal prediction
\beq \label{eq:gamma:approx:bifur}
  \gamma \approx 3-\frac{53}{84}(\widehat U^p_1)^2.
\eeq
This relation suggests that quasi-periodic waves may bifurcate from
small-amplitude periodic waves for $\gamma$ slightly below $3$.
We therefore fix $\gamma=2.99$ throughout this subsection.

We compute the primary periodic branch using $N=32$ independent real
Fourier coefficients and $M=128$ equally spaced grid points. We use
$\widehat U^p_1$ as the continuation parameter and solve for the wave
speed $c$ and the remaining Fourier coefficients.
As the amplitude $A$ tends to zero, $c$ approaches the linear
prediction $\gamma-1=1.99$.

\begin{figure}[!htbp]
\centering
\includegraphics[width=0.7\linewidth]{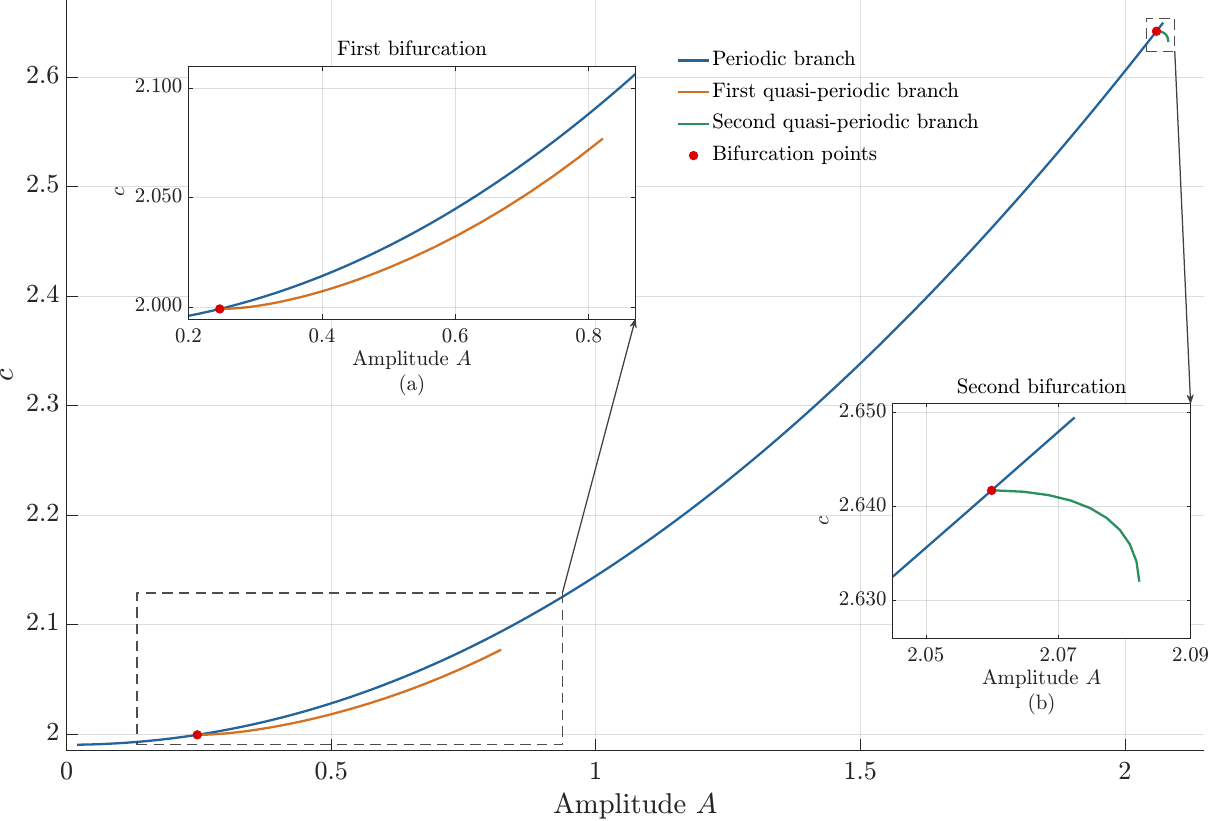}
\caption{Wave speed $c$ versus amplitude $A$ for $\gamma=2.99$.
The blue curve represents the primary periodic branch. The orange and
green curves represent the quasi-periodic branches emerging from the
first and second bifurcation points, respectively. Red dots mark the
bifurcations. Insets~(a) and~(b) enlarge the corresponding boxed regions.}
\label{fig:bifurcation}
\end{figure}

 To locate possible quasi-periodic bifurcations, we monitor the signed smallest singular value of the $33\times33$ truncated Bloch matrix $B_{\sqrt{2}}$ with $n=16$. 
 We detect two sign changes along the primary periodic branch and refine each zero using Ridders' method.
\autoref{tab:qp_bifurcations} lists the two bifurcation points,
marked by red dots in \autoref{fig:bifurcation}.

\begin{table}[!htbp]
\centering
\small
\setlength{\tabcolsep}{10pt}
\begin{tabular}{@{}lrrr@{}}
\toprule
Bifurcation & $\widehat U^p_1$ & $A$ & $c$ \\
\midrule
First  & $0.12474251$ & $0.24691063$ & $1.99909002$ \\
Second & $1.13287813$ & $2.05994485$ & $2.64171698$ \\
\bottomrule
\end{tabular}
\caption{Quasi-periodic bifurcation points on the primary periodic
branch for $\gamma=2.99$ and $k=\sqrt{2}$. The amplitude is the
crest height above the mean, $A=\max_x U^p(x)-\widehat U^p_0$.}
\label{tab:qp_bifurcations}
\end{table}

For $\gamma=2.99$, the quadratic approximation~\eqref{eq:gamma:approx:bifur}
predicts
\beqs
  \widehat U^p_1\approx\sqrt{\frac{84(3-\gamma)}{53}}\approx0.125893.
\eeqs
This prediction is $0.92\%$ above the computed value of
$\widehat U^p_1$ at the first bifurcation. The second bifurcation
occurs much farther along the periodic branch, at
$\widehat U^p_1\approx1.132878$, and is not captured by the local
quadratic approximation.

 At each bifurcation point, we perturb the periodic wave in the direction determined by the approximate null vector of $B_{\sqrt{2}}$.
The initial guess for the quasi-periodic solver is
\beqs
\tU_{\mathrm{init}}(x_1,x_2)=U^p_{\mathrm{bif}}(x_1)
      +2\delta\,\mathrm{Re}\bigl(e^{ix_2}v_0(x_1)\bigr),
\eeqs
 where $U^p_{\mathrm{bif}}$ is the periodic profile at the corresponding bifurcation point, $v_0$ is the periodic part of the computed Bloch eigenfunction, and $\delta$ is a small nonzero real parameter.
We continue each secondary branch by prescribing $\widehat U_{0,1}$
and solving for $c$ and all remaining Fourier coefficients, including
$\widehat U_{1,0}$. For both branches, we use a rectangular truncation
  with $N_L=256$ and $N_W=32$.
We evaluate the residual on a uniform $M_1\times M_2=640\times512$
grid on $\mbb T^2$.

As shown in \autoref{fig:bifurcation}, both secondary branches
initially extend toward larger amplitudes, but the wave speed changes
in opposite directions. In inset~(a), $c$ increases along the first
quasi-periodic branch but remains below the speed of the periodic
wave at the same amplitude. In inset~(b), $c$ decreases along the
second quasi-periodic branch while it continues to increase along
the periodic branch.

\begin{figure}[!htbp]
\centering
\includegraphics[width=\linewidth]{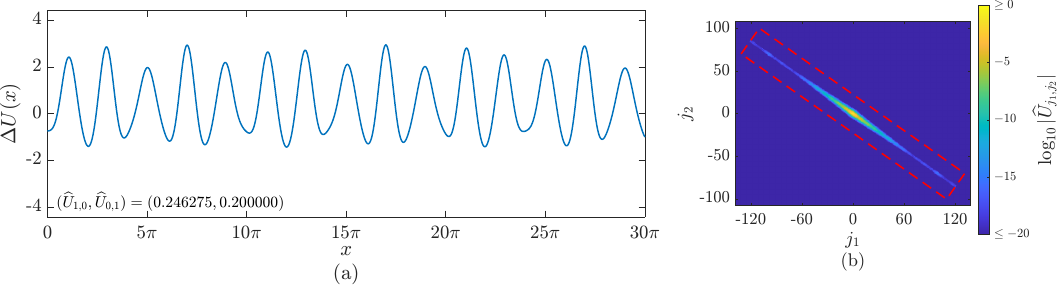}
\caption{Solution on the first quasi-periodic branch with
$\widehat U_{1,0}\approx0.246275$ and $\widehat U_{0,1}=0.20$.
(a)~Difference from the periodic wave at the first bifurcation.
(b)~Fourier spectrum $\log_{10}|\widehat U_{j_1,j_2}|$ of the full
quasi-periodic solution. The red dashed rectangle bounds the retained
Fourier modes.}
\label{fig:first_qp_difference}
\end{figure}

\begin{figure}[!htbp]
\centering
\includegraphics[width=\linewidth]{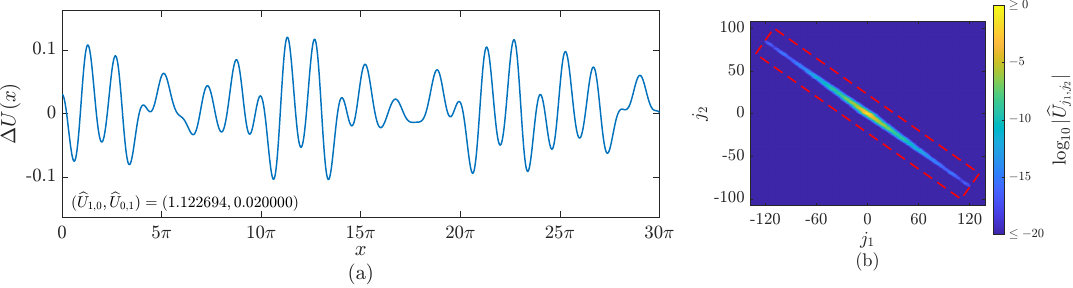}
\caption{Solution on the second quasi-periodic branch with
$\widehat U_{1,0}\approx1.122694$ and $\widehat U_{0,1}=0.02$.
(a)~Difference from the periodic wave at the second bifurcation.
(b)~Fourier spectrum of the full quasi-periodic solution, with the
same color scale and truncation as in \autoref{fig:first_qp_difference}(b).}
\label{fig:second_qp_difference}
\end{figure}

Near each bifurcation, the quasi-periodic profile closely resembles
the periodic wave from which it bifurcates. To make the differences
visible, we plot
\beqs
  \Delta U(x)=\tU(x,\sqrt{2}x)-U^p_{\mathrm{bif}}(x),
  \qquad 0\leq x\leq30\pi,
\eeqs
in panel~(a) of \autoref{fig:first_qp_difference} and
\autoref{fig:second_qp_difference}. In each case the reference wave
is fixed at the bifurcation point. Panel~(b) shows the Fourier
spectrum of the full quasi-periodic solution.

 The differences in \autoref{fig:first_qp_difference}(a) and \autoref{fig:second_qp_difference}(a) are quasi-periodic: in both cases, the modes $(1,0)$ and $(0,1)$ remain nonzero after subtraction. In \autoref{fig:first_qp_difference}(a), the coefficient of the fundamental periodic mode increases from $0.124743$ to $0.246275$, contributing approximately $0.243065\cos x$ to $\Delta U$.
In \autoref{fig:second_qp_difference}(a), the corresponding change is only $-0.010184$.
Here, the mixed modes $(3,-1)$ and $(2,-1)$ have coefficients of approximately $0.019724$ and $-0.015115$, respectively, comparable in magnitude to $\widehat U_{0,1}=0.02$.
Thus, in the first example, the two fundamental modes contribute
substantially to $\Delta U$, whereas in the second example, the
contributions of the mixed modes $(3,-1)$ and $(2,-1)$ are both
larger in magnitude than that of the fundamental periodic mode
$(1,0)$.
The spectra in panel~(b) of both figures show that the nonzero coefficients extend well beyond the line $j_2=0$ and concentrate along a narrow band parallel to the small-divisor lines.

\section{Conclusion}\label{sec:conclusion}
In this paper, we established the existence of small-amplitude, spatially quasi-periodic traveling waves bifurcating from the trivial solution of the Kawahara equation.
Our proof uses the Hamiltonian structure of the traveling-wave equation and a parameter-dependent KAM theorem.
 For fixed wave numbers $1$ and $k>1$, with $k$ Diophantine and the positive leading cosine amplitudes $a$ and $b$ comparable, the wave speed $c$ and the dispersion parameter $\gamma$ differ from their linear values by $O((a+b)^2)$.

 For $k=\sqrt{2}$, we computed three branches with different ratios of the two primary Fourier coefficients.
 At small amplitudes, the computed wave speeds and dispersion parameters agree well with the formal quadratic predictions.
Numerical continuation also allowed us to follow these branches
beyond the small-amplitude regime. For example, on the branch with
$\widehat U_{1,0}/\widehat U_{0,1}=5$, the wave speed initially
increases with amplitude, reaches a maximum, and then decreases.

Our computations also provide evidence for a second mechanism by which quasi-periodic traveling waves arise.
 For $k=\sqrt{2}$ and $\gamma=2.99$, we detected two quasi-periodic bifurcations along a single primary branch of $2\pi$-periodic traveling waves.
In the periodic limit, one primary Fourier coefficient tends to zero while the other remains nonzero.
Our existence theorem therefore does not apply, since it requires the two leading amplitudes to be comparable.
Nevertheless, the formal periodic limit of the quadratic expansion predicts $\widehat U^p_1$ at the first bifurcation with a relative error of only $0.92\%$.

A natural next step is to use the computed profiles as approximate
solutions in a computer-assisted proof (CAP) of the existence of
nearby quasi-periodic traveling waves, both at larger amplitudes
and on the secondary branches. One possible approach is to adapt
the \emph{a posteriori} KAM framework developed in
\cite{Figueras:Haro:Luque:17:KAM,Haro:Luque:19:KAM}.
 The main challenges are to control the small divisors and to implement the validation efficiently using high-precision interval arithmetic.

\section*{Acknowledgments}
This work began as an undergraduate summer research project.  Mariia Iepishkina and Xinyu Zhao gratefully acknowledge support from the National Science Foundation under grant DMS-2511663.
 Xinyu Zhao also thanks Daniel Massatt for helpful comments on the rotated rectangular truncation and Jonathan Jaquette for insightful suggestions on computer-assisted proofs. ChatGPT was only used to proofread and polish the manuscript.

\bibliographystyle{abbrv}

\bibliography{kawahara_references}

\end{document}